\documentclass[11pt,a4paper]{article}
\usepackage[margin=27mm]{geometry}
\usepackage{amsmath,amssymb,amsthm,booktabs}
\usepackage[hidelinks]{hyperref}
\hypersetup{pdftitle={Every cage of girth six is bipartite},pdfauthor={Slobodan Filipovski}}
\newtheorem{theorem}{Theorem}
\newtheorem{corollary}[theorem]{Corollary}
\newcommand{\dist}{\operatorname{dist}}
\newcommand{\doi}[1]{\href{https://doi.org/#1}{\texttt{#1}}}
\begin{document}
\begin{center}
{\LARGE\bfseries Every cage of girth six is bipartite\par}
\vspace{12pt}
{\large Slobodan Filipovski\par}
\medskip
{\small University of Primorska, UP FAMNIT, Koper, Slovenia\\
\href{mailto:slobodan.filipovski@famnit.upr.si}{\texttt{slobodan.filipovski@famnit.upr.si}}\par}
\end{center}

\begin{abstract}
We answer Wong's question for girth six by proving that every $(k,6)$-cage is bipartite. The proof rests on a lower bound for the order of a nonbipartite graph of minimum degree $\delta\geq2$ and even girth $g$. If a shortest odd cycle has length $h$, then the graph has at least $(h/g)M(\delta,g)$ vertices, where $M(\delta,g)$ is the Moore bound. For girths eight and twelve the same argument gives bipartiteness of all cages of sufficiently large degree.
\end{abstract}

\section{Introduction}

A $(k,g)$-cage is a $k$-regular graph of girth $g$ with as few vertices as possible. We denote its order by $n(k,g)$. All graphs considered here are finite, simple and undirected.

In his survey on cages, Wong~\cite{W} asked whether every cage of even girth is bipartite. Exoo and Jajcay~\cite{EJ} trace the question back to Harary, who conjectured an affirmative answer in the 1970s. For girth four the answer is immediate, as the only $(k,4)$-cage is $K_{k,k}$. The first case of interest is therefore girth six.

Balbuena and Salas~\cite[Theorem~3.5]{BS} proved that a $(k,6)$-cage is bipartite provided it contains no odd cycle of length at most $2k-1$. Thus, if a counterexample exists, it must contain a short odd cycle. We show that even in the extreme case when a shortest odd cycle has length seven, the graph has too many vertices to be a cage.

\begin{theorem}\label{main}
For every $k\geq3$, every $(k,6)$-cage is bipartite.
\end{theorem}

To see where the difficulty lies, recall the Moore bound for even girth $g=2r$,
\begin{equation}\label{moore}
 n(k,g)\geq M(k,g)=2\sum_{i=0}^{r-1}(k-1)^i.
\end{equation}
The difference between the order of a $k$-regular graph of girth $g$ and $M(k,g)$ is its \emph{excess}. Biggs and Ito~\cite[Theorem~A]{BI} proved that a $k$-regular graph of even girth $g\geq6$ and excess at most $k-2$ is bipartite, and observed on p.~4 that $k-1$ also suffices. For spectral results on bipartite graphs of excess four and on antipodal cages of small excess, see~\cite{F4,FA}.

A cage has the least possible excess for its degree and girth, but how small is this minimum? To apply the observation of Biggs and Ito one would need to know that $n(k,g)\leq M(k,g)+k-1$. Even for girth six it is far from clear how to construct graphs of this order for arbitrary $k$.

Consider, for instance, $k=15$. The Moore bound is $422$, so the observation of Biggs and Ito applies up to order $436$. The affine plane of order $16$ gives, by the construction in Section~\ref{six}, a graph on $480$ vertices. It follows that the excess of a cage is at most $58$, whereas we would need an upper bound of $14$ to apply their result. On the other hand, we shall see that a nonbipartite $15$-regular graph of girth six has at least $\lceil 7\cdot422/6\rceil=493$ vertices. Thus the construction suffices to settle the question for degree $15$, without determining $n(15,6)$.

We use the same comparison for every degree. The lower bound comes from counting how often a vertex can occur in the Moore trees rooted at the edges of a shortest odd cycle.

\section{A shortest odd cycle}

Eze et al.~\cite{Eze} ask for the smallest order of a nonbipartite $k$-regular graph of given even girth $g$. It is useful to keep track of the length $h$ of a shortest odd cycle. The two lengths $g$ and $h$ form the girth pair of the graph, a notion introduced by Harary and Kov\'acs~\cite{HK}. We follow~\cite{BS} in writing the shorter length first.

The following bound holds under a minimum degree assumption.

\begin{theorem}\label{bound}
Let $G$ be a nonbipartite graph of minimum degree $\delta\geq2$ and even girth $g=2r$. If $h$ is the length of a shortest odd cycle in $G$, then
\begin{equation}\label{order}
 |V(G)|\geq \frac{h}{g}M(\delta,g).
\end{equation}
\end{theorem}

Theorem~\ref{bound} is related to a bound of Du Preez~\cite[Lemma~3.3 of the preprint]{DP}. A cycle is \emph{isometric} if the distance between any two of its vertices is the same on the cycle as in the graph. If $q$ is the length of a longest isometric cycle and $q>3g-3$, Du Preez obtains the lower bound $(q/g)M(\delta,g)$.

A shortest odd cycle is isometric. Indeed, if a path were shorter than both arcs between its ends, adjoining it to either arc would give a closed walk of length less than $h$. One of these two walks would be odd, a contradiction. Thus $q\geq h$, and for $h>3g-3$ the theorem already follows from the result of Du Preez. We use the same counting argument, with a different estimate for the overlaps that works all the way down to $h=g+1$.

\begin{proof}
Let $C$ be a shortest odd cycle and put $s=r-1$. For each edge $uv$ of $C$ take the set
\[
 D(uv)=\{x\in V(G):\min\{\dist(x,u),\dist(x,v)\}\leq s\}.
\]
The usual proof of the Moore bound gives $|D(uv)|\geq M(\delta,g)$. Indeed, grow a tree to depth $s$ from each of $u$ and $v$, avoiding $uv$ at the first step. Each vertex at depth less than $s$ has at least $\delta-1$ children. A repeated vertex on one side would give a cycle of length at most $2s$, and a meeting of the two trees would give one of length at most $2s+1$.

It remains to see how many times a vertex can be counted. Fix a vertex $x$ in the component of $C$ and write $h=2m+1$. If $x$ lies on $C$, the $s$ edges on either side of $x$ and the next edge in each direction already account for $2s+2=g$ occurrences. We claim that no vertex, on or off $C$, can occur more often.

Walk round $C$, recording the distances from $x$. Consecutive entries differ by at most one. Two consecutive entries must agree, for otherwise their parities would alternate around an odd cycle.

Delete an edge joining two vertices with the same entry $d$, and write the resulting path as $v_0,v_1,\ldots,v_{2m}$. Shortest paths from $x$ to the two ends, together with the deleted edge, form an odd closed walk of length $2d+1$. As every odd closed walk contains an odd cycle, $2d+1\geq h$. Hence $d\geq m$. Measuring from both ends of the path, we obtain
\[
 \dist(x,v_i)\geq\max\{d-i,d-(2m-i)\}
 =d-m+|m-i|\geq |m-i|.
\]
Consequently all vertices of $C$ within distance $s$ of $x$ lie between $v_{m-s}$ and $v_{m+s}$ on the path. Since $m\geq r>s$, the only edges of $C$ incident with this subpath are its $2s$ edges and the two edges leaving it. Thus $x$ belongs to at most $2s+2=g$ sets, as claimed. Summing over the edges of $C$ gives
\[
 hM(\delta,g)\leq\sum_{f\in E(C)}|D(f)|\leq g|V(G)|.\qedhere
\]
\end{proof}

For a nonbipartite $k$-regular graph of even girth $g$, the excess $e$ therefore satisfies
\[
 e\geq \frac{h-g}{g}M(k,g)\geq\frac{M(k,g)}{g},
\]
where the second inequality uses only $h\geq g+1$. We record the contrapositive for later use.
\begin{corollary}\label{cor}
Every $k$-regular graph of even girth $g$ and excess less than $M(k,g)/g$ is bipartite.
\end{corollary}

For $k\geq3$ and $g=2r\geq6$, the mean of $1,k-1,\ldots,(k-1)^{r-1}$ is at least the mean of the first three terms. Hence
\[
 \frac{M(k,g)}{g}\geq\frac{k^2-k+1}{3}
 = k-1+\frac{(k-2)^2}{3}>k-1.
\]
This comparison with Biggs and Ito concerns only bipartiteness. Their theorem also gives information about the diameter.

\section{Proof of Theorem~\texorpdfstring{\ref{main}}{1}}\label{six}

By Corollary~\ref{cor}, it suffices to prove
\begin{equation}\label{target}
 n(k,6)<\frac76 M(k,6)=\frac73(k^2-k+1).
\end{equation}
It is enough to exhibit one $k$-regular graph of girth six whose order is below the right-hand side of~\eqref{target}. Indeed, every cage has order at most that of the graph we exhibit.

If $k-1$ is a prime power, take the incidence graph of a projective plane of order $k-1$. Each point lies on $k$ lines and each line contains $k$ points. Two points determine a unique line, and three noncollinear points together with their joining lines give a $6$-cycle. The graph thus has girth six and order $2(k^2-k+1)=M(k,6)$. We may henceforth assume that $k-1$ is not a prime power.

We turn to the affine plane over a field $\mathbb F_Q$, where $Q\geq k$ is a prime power. The freedom to choose the first coordinates of the points and the slopes of the lines independently allows us to prescribe the degree. Choose two $k$-element subsets $S,T$ of $\mathbb F_Q$. Take disjoint copies of $S\times\mathbb F_Q$ and $T\times\mathbb F_Q$ as the two vertex classes, with incidence given by
\[
 (x,y)\sim(a,b)\quad\Longleftrightarrow\quad y=ax+b.
\]
For a point $(x,y)$ and a slope $a\in T$ there is exactly one choice of $b$. Conversely, for a line $(a,b)$ and $x\in S$ there is exactly one choice of $y$. We obtain a $k$-regular bipartite graph on $2kQ$ vertices. Two distinct points lie on at most one common line, so the graph contains no $4$-cycle. For related constructions see~\cite{AB}.

We need only choose $Q$ so that
\begin{equation}\label{ineq}
 6kQ<7(k^2-k+1).
\end{equation}
Under this condition the graph has girth exactly six. Otherwise its order would be at least $M(k,8)$, whereas
\[
 2kQ< M(k,6)+\frac{k^2-k+1}{3}<M(k,6)+2(k-1)^3=M(k,8).
\]
Here $(k^2-k+1)/3\leq(k-1)^2$ for $k\geq3$.

For $k\geq48$, Breusch~\cite{B} gives a prime $Q$ between $k$ and $9k/8$. This suffices, since
\[
 7(k^2-k+1)-6kQ\geq \tfrac14 k(k-28)+7>0.
\]
For $k\leq20$ the assumption on $k-1$ leaves only
\[
 7,\ 11,\ 13,\ 15,\ 16,\ 19.
\]
Except for $15$, these are all prime powers. Taking $Q=k$ gives $7(k^2-k+1)-6kQ=k(k-7)+7>0$. For $k=15$ take $Q=16$, which gives a difference of $37$.

For the remaining degrees, observe that~\eqref{ineq} can be written as $Q<\frac76(k-1+1/k)$. The right-hand side is increasing for $k>1$. Thus a prime power $Q$ that works for $k=a$ works throughout the interval $a\leq k\leq Q$. The last row of the table gives the difference between the two sides of~\eqref{ineq} at the left endpoint.
\[
\begin{array}{lrrrrrrr}
\toprule
a&21&24&26&30&33&38&44\\
Q&23&25&29&32&37&43&47\\
\midrule
7(a^2-a+1)-6aQ&49&271&33&337&73&45&843\\
\bottomrule
\end{array}
\]
The seven intervals cover all integers from $21$ to $47$. This proves~\eqref{target} and hence Theorem~\ref{main}.\hfill$\square$

\section{Girths eight and twelve}

The proof for girth six uses the affine plane to keep the order small while adjusting the degree. If we allow a finite number of exceptional degrees, there is a simpler way to adjust the degree. It works equally well for the incidence graphs of generalized quadrangles and generalized hexagons.

\begin{corollary}
Let $g\in\{8,12\}$. For all sufficiently large $k$, every $(k,g)$-cage is bipartite.
\end{corollary}
\begin{proof}
Let $q$ be the least prime at least $k-1$. By the prime number theorem $q/(k-1)\to1$. For $g=8$ take a generalized quadrangle of order $(q,q)$, and for $g=12$ a generalized hexagon of order $(q,q)$. In either case the incidence graph is bipartite, has degree $q+1$ and girth $g$, and has $M(q+1,g)$ vertices~\cite{EJ}.

A regular bipartite graph of positive degree has a perfect matching by Hall's theorem. Removing it leaves a regular bipartite graph of degree one less. After $q+1-k$ such deletions we obtain a $k$-regular graph on the same vertex set. Its girth cannot decrease, but we must still rule out the possibility that all cycles of length $g$ have disappeared.

For fixed $g$, the leading term of $M(k,g)$ is $2(k-1)^{g/2-1}$. Hence, as $k\to\infty$,
\[
 \frac{M(q+1,g)}{M(k,g)}\longrightarrow1
 \qquad\text{and}\qquad
 \frac{M(k,g+2)}{M(k,g)}\longrightarrow\infty.
\]
In particular, $M(q+1,g)<M(k,g+2)$ for large $k$. Since the graph is bipartite, an increase in girth would give girth at least $g+2$, contrary to the Moore bound. We have therefore shown that
\[
 n(k,g)\leq M(q+1,g)<(1+1/g)M(k,g)
\]
for all sufficiently large $k$, where the last inequality follows from the first limit. Corollary~\ref{cor} finishes the proof.
\end{proof}

\end{document}